\documentclass[11pt, reqno]{amsart}

\usepackage{setup}

\newcommand{\cA}{\mathcal{A}}

\newcommand{\cD}{\mathcal{D}}

\newcommand{\cG}{\mathcal{G}}
\newcommand{\cH}{\mathcal{H}}
\newcommand{\cI}{\mathcal{I}}

\newcommand{\cP}{\mathcal{P}}
\newcommand{\cS}{\mathcal{S}}

\newcommand{\bI}{\mathbb{I}}

\newcommand{\bR}{\mathbb{R}}

\DeclareMathOperator{\E}{E}

\DeclareMathOperator{\Frags}{Frags}
\DeclareMathOperator{\Frag}{Frag}
\DeclareMathOperator{\Res}{Res}

\newcommand{\dd}{\mathop{}\!\mathrm{d}}

\title[On the Campos-Samotij-Cheng conjecture]{On the Campos-Samotij-Cheng conjecture}

\author[M. Ortega]{Miquel Ortega}
\email{maths@miquelortega.net}
\address{School of Mathematics, University of Birmingham, UK.
Supported by the EPSRC New Investigator Award EP/Y006399/1.}

\begin{document}

\begin{abstract}
        Given a $k$-bounded hypergraph $\cH$, the Campos-Samotij-Cheng
        conjecture bounds the probability that a random set of vertices contains
        no edge of $\cH$ in terms of the minimum weight of a cover,
        with a dependence on $k$ that is tight up to constants.
        We present a proof of the conjecture up to an additional logarithmic
        factor in the number of vertices of $\cH$.

        A straightforward application of this result is to complete an argument
        of Campos, Morris, Morris and Riordan proving universality in $G(n, p)$
        for spanning bounded-degree graphs down to the $1$-density threshold. We
        also take the opportunity to introduce a lower-tail version of the
        conjecture. Finally, we deduce a weak version of the lower tail
        statement from the main result, and show how it yields a variant of a
        recent generalised hypergraph container theorem.
\end{abstract}
\maketitle

\section{Introduction}


        Given hypergraphs $\cG, \cH$ on a vertex set $V$, we say that $\cG$
        \emph{covers} $\cH$ if, for every $E \in \cH$, there exists $F \in \cG$
        with $F \subseteq E$. We write
        \[
                \tau_p(\cH) = \min_{\cG} w_p(\cG) = \min_{\cG} \sum_{E \in \cG} p^{|E|},
        \]
        where the minimum  runs over all covers $\cG$ of $\cH$ that do not
        contain the empty set. Given a cover $\cG$ achieving this
        minimum, Harris's inequality gives
        \begin{equation}
                \label{eq:harris_bound}
                \Pr(\cH[V_p] = \varnothing) \geq \Pr(\cG[V_p] = \varnothing) \geq
                \prod_{e \in \cG} (1-p^{|e|}) \geq e^{-2\tau_{p}(\cH)}
        \end{equation}
        for $0 \leq p \leq 1/2$.
        A daring conjecture of Campos and Cheng, that would answer a previous
        question of Campos and Samotij (see \cite[Conjecture 1.3]{2026.cc} and
        \cite[Question 7.1]{2024.cs}) says, in very loose terms, that such
        covers capture all obstructions to $V_p$ containing an element of $\cH$,
        up to a logarithmic factor in the uniformity of the hypergraph. With our
        notation, it claims the existence of a universal constant $C > 0$ such
        that, for every $k$-bounded hypergraph $\cH$ the non-existence
        probability admits the bound
        \begin{equation}
                \label{eq:ccs-conjecture}
                \Pr(\cH[V_{\kappa p}] = \varnothing) \leq
                \exp\left(-\frac{\kappa}{4} \tau_p(\cH)\right)
        \end{equation}
        for $\kappa=C\log k$. Here, the dependence on $k$ is the main content of the
        conjecture, since a similar result with $\kappa = O(k^2)$ follows from
        Janson's inequality (see \cite[Section 7]{2024.cs}). 
        The main point of this work is to prove this conjecture up to
        a logarithmic factor in the number of vertices.
        \begin{theorem}
                \label{theo:ccs_logn}
                Let $k \geq 2$, $n \geq 3$ be integers, and $\cH$ a $k$-bounded
                hypergraph on a vertex set $V$ of
                size $n$. Set $\kappa = 2^{10} \log k \log n$ and let $0 < p
                \leq 1/\kappa$. Then
                \[
                        \Pr(\cH[V_{\kappa p}] = \varnothing) \leq
                        \exp\left(-\frac{\kappa}{4}\tau_p(\cH)\right).
                \]
        \end{theorem}

        As is explained in more detail in \cite{2026.cc}, the conjecture of
        Campos, Samotij, and Cheng draws a beautiful connection between two
        fundamental topics of probabilistic combinatorics.

        On the one hand, when $\tau_p(\cH) \approx 1$, the conjecture is
        essentially a reformulation of the Kahn-Kalai conjecture \cite{2007.kk},
        now the Park-Pham theorem \cite{2024.pp}. The result of Park and Pham
        says that the probability threshold, the value of $p$ where
        $\Pr(\cH[V_p] = \varnothing) = 1/2$, is at most an $O(\log k)$ factor
        away from the expectation threshold, the value of $p$ where $\tau_p(\cH)
        = 1/2$. The Campos-Samotij-Cheng conjecture may be viewed as a similar
        description of the value of $p$ such that $\Pr(\cH[V_p] = \varnothing) =
        \alpha$, where $\alpha$ is arbitrary and hence may vary with the size of
        the hypergraph. Park and Pham's proof was the culmination of a series of
        papers \cite{2010.talagrand, 2021.alwz, 2021.fknp} leading to a general
        description of the location of coarse thresholds for monotone properties
        \cite{1987.bt}. This provided a simple and unified approach to a vast
        body of literature (see \cite[Section 7]{2021.fknp} for some examples of
        this).

        At the other extreme, when $\tau_p(\cH) = \Omega(pn)$ is close to its
        maximum value, the bound \eqref{eq:ccs-conjecture} is tied to the study
        of extremal results in random sets. Since the 1990s, a common question
        in probabilistic combinatorics has been when a random
        structure, such as $G(n, p)$, satisfies an analogue of an extremal result
        that is already known in the complete setting, such as Turán's theorem. 
        Eventually, Schacht \cite{2016.schacht} and, independently, Conlon and
        Gowers \cite{2016.cg} developed general approaches to this question.
        Some time later, the method of hypergraph containers was discovered
        independently by Saxton and Thomason \cite{2015.st} and Balogh, Morris
        and Samotij \cite{2015.bms}. This provided an alternative route to
        answer such questions and was also able to solve some problems that were
        inaccessible to previous tools (see \cite{2018.bms} or the papers cited
        above for more details).

        Recently, the groundbreaking work of Campos and Samotij \cite{2024.cs}
        introduced new perspectives on the hypergraph container method, inspired
        by ideas from the hard-core model (see \cite{2027.dk}) and the
        Kahn-Kalai conjecture. In particular, they showed that
        \eqref{eq:ccs-conjecture} would imply a tight version of the hypergraph
        container theorem.  Their work has already had significant
        applications. Notably, Aragão, Campos, Dahia, Filipe and Marciano
        \cite{2025.acdfm} extended results in \cite{2024.cs} to prove
        exponential upper bounds on induced Ramsey numbers. Very recently,
        Campos and Cheng have established a container theorem with nearly tight
        bounds for hypergraphs where $k \geq n^{\Omega(1)}$ by proving a result
        equivalent to Theorem \ref{theo:ccs_logn} in the regime $\tau_p(\cH) =
        \Omega(pn)$. This has been used by Campos, Dahia, Marciano, and Mota
        \cite{2026.cdmm} to improve the upper bounds on size-Ramsey numbers, and
        by Campos, Morris, Morris, and Riordan \cite{2026.cmmr} to prove the
        following result on universality of random graphs.
        \begin{theorem}[Campos-Morris-Morris-Riordan]
                Let $\Delta \geq \lambda \geq  1$ and $\epsilon > 0$ be fixed.
                If $p \geq n^{-1/\lambda + \epsilon}$, then with high probability
                $G(n, p)$ contains every graph $H$ with $n$ vertices, $\Delta(H)
                \leq \Delta$ and $m_2(H) \leq \lambda$.
        \end{theorem}
        Here, the $2$-density $m_2(H)$ is the maximum of $(e(F)-1)/(v(F)-2)$
        over all subgraphs $F \subseteq H$ with $v(F) \geq 3$. Their approach
        also provides improved bounds on the threshold conditional on a bound
        such as \eqref{eq:ccs-conjecture} (see \cite[Theorem 5.3]{2026.cmmr} and
        the surrounding discussion). Together with the argument that we will
        present, this gives an unconditional proof of the following.
        \begin{theorem}
                \label{theo:universality}
                Let $\Delta \geq \lambda \geq  1$ and $\epsilon > 0$ be fixed.
                If $p \geq n^{-1/\lambda + \epsilon}$, then with high probability
                $G(n, p)$ contains every graph $H$ with $n$ vertices, $\Delta(H)
                \leq \Delta$ and $m_1(H) \leq \lambda$.
        \end{theorem}
        Here $m_2(H)$ has been replaced by $m_1(H)$,
        the maximum of $e(F)/(v(F)-1)$ over all
        subgraphs $F \subseteq H$ with $v(F) \geq 2$. This determines the
        threshold for universality of graphs with maximum degree at most
        $\Delta$ up to a factor of $n^{o(1)}$, a longstanding folklore
        conjecture (stated explicitly by Ferber, Kronenberg and Luh
        \cite{2019.fkl}). In impressive work, Han and Zhan \cite{2026.hz}
        have obtained a significantly stronger result that in particular
        strengthens Theorem \ref{theo:universality} by replacing the
        $n^{\varepsilon}$ term with $O(\log n)$, using ideas from statistical
        mechanics. They also announce a proof of the full Campos-Samotij-Cheng
        conjecture which uses different methods from the ones we discuss here.

        As should hopefully be clear by now, measuring the weight of a
        hypergraph in terms of the weight of its minimum cover is a fruitful
        idea in the context of probabilistic combinatorics and particularly so
        in the case of hypergraph containers. In this sense, we think that the
        following conjectural generalisation of \eqref{eq:ccs-conjecture}, which
        was the starting point of our investigations, may also be of interest.

        \begin{conjecture}
                \label{conj:lower_tail} There
                exists a universal constant $C > 0$ such that the following
                holds for every integer $k\geq 2$.
                If $\cH$ is a $k$-bounded hypergraph on a vertex set $V$,
                then
                \[
                        \mathbb{P}\left(
                                \tau_q\bigl(\cH[V_{Cp/q}]\bigr) \leq \tau_p(\cH)
                        \right)
                        \leq \exp\left(-\frac{\tau_p(\cH)}{q}\right)
                \]
                for $0 < Cp \leq q \leq 1/4\log(k)$.
        \end{conjecture}
        We regard this as a lower tail version of the Campos-Samotij-Cheng
        conjecture. Indeed, taking $q=1/4\log(k)$ in the previous conjecture
        implies a slightly weaker version of \eqref{eq:ccs-conjecture}, since $\tau_q(\cH[V_{\kappa p}]) = 0
        \leq \tau_p(\cH)$
        whenever $\cH[V_{\kappa p}] = \varnothing$. We obtain a partial result
        towards this conjecture. Much as in
        Janson's inequality, it turns out that lower tail statements may be
        deduced from non-existence bounds. In particular, we show that Theorem
        \ref{theo:ccs_logn} implies its corresponding lower tail version.
        \begin{theorem}
                \label{theo:lower_tail_ccs}
                Let $k \geq 2$, $n \geq 3$ be integers and $\cH$ be a $k$-bounded hypergraph on a vertex set $V$ of
                size $n$. Set $\kappa = 2^{13} \log k \log n$ and let $0< 
                \kappa p \leq q \leq 1$. Then
                \[
                        \mathbb{P}\left(
                                \tau_q\bigl(\cH[V_{\kappa p/q}]\bigr) \leq \tau_p(\cH)
                        \right)
                        \leq \exp\left(-\frac{\tau_p(\cH)}{q}\right).
                \]
        \end{theorem}

        From this estimate, coupled with a theorem of Campos and Samotij
        \cite{2024.cs}, it is not hard to deduce a generalised container
        theorem, which has a similar flavour to Theorem 4.1 in \cite{2025.acdfm}.
        The informal slogan for usual hypergraph containers is that
        ``independent sets may be covered by a small family of
        almost-independent sets''. The following result corresponds
        to the natural generalisation
        ``$q$-almost-independent sets may be covered by a small family of
        $p$-almost-independent sets''.

        \begin{theorem}
                \label{theo:containers}
                Let $k \geq 2$, $n \geq 3$ be integers, and
                $\cH$ a $k$-uniform hypergraph on a vertex set $V$ with $n$
                vertices. Set $\kappa = 2^{14}(\log k)(\log n)$. For
                every $0 < p \leq q  \leq 1$ and $0 < \delta < 1$ with
                $\kappa p \leq \delta q$, there exists a family of
                \emph{fingerprints} $\cS \subseteq \cP(V)$ and
                functions
                \[
                        f \colon \cP(V) \to \cS \qquad \text{and} \qquad g
                        \colon \cS \to \cP(V)
                \]
                satisfying:
                \begin{itemize}
                        \item Every fingerprint $S \in \cS$ has at most
                                $\kappa p n / (\delta q)$ elements.
                        \item For every set $I \subseteq V$ with $\tau_q(\cH[I])
                                \leq \delta pn$, its associated fingerprint
                                $f(I)$ and \emph{container} $g(f(I))$ satisfy
                                $f(I) \subseteq I \subseteq g(f(I))$.
                        \item For every $S \in \cS$ its associated container
                                satisfies $\tau_p(\cH[g(S)]) \leq \kappa \delta  pn$.
                \end{itemize}
        \end{theorem}
         Note that, if we set $q=\Omega(1)$, we obtain a result similar to
         Theorem 1.1  in
         \cite{2026.cc}. The main point of the theorem is to illustrate the kind
         of container results one obtains from lower-tail bounds, and it is only
         useful in applications where $\kappa$ may be regarded as a small error
         term.

        \subsection*{Related work}
        As we already mentioned, during the preparation of this manuscript Han
        and Zhan \cite{2026.hz} made public a preliminary version of their results on
        universality, where they announced the proof of the full
        Campos-Samotij-Cheng conjecture using different methods. Since then, one
        can obtain a similar result to Theorem \ref{theo:ccs_logn} with few
        prompts to an AI model. The argument that we present was obtained
        previously in an independent manner, and we believe both the methods we
        discuss and their presentation may still be of interest.

        \subsection*{Organisation} In Section \ref{sec:overview} we give an
        informal description of the proof and its relation with the argument in
        \cite{2026.cc}. We then prove some elementary facts and reduce the main
        theorem to our key lemma in Section \ref{sec:prelims}, and give the
        central argument in Section \ref{sec:main_proof}. Finally,
        in Section \ref{sec:lower_tail} we address the lower tail version of the
        conjecture and its associated container theorem.
        \subsection*{Use of AI}
        This work is a product of several months' interaction between the author
        and an AI model, over the course of which the model provided many of the
        fundamental ideas of the proof.
        In a way, the
        argument has its origins in the author's attempt to understand the
        recent breakthrough on upper bounds for the induced Ramsey numbers by
        Aragão, Campos, Dahia, Filipe and Marciano \cite{2025.acdfm}. In this
        process, the author observed that an estimate similar to Conjecture
        \ref{conj:lower_tail} would significantly simplify some of the key steps
        in \cite{2025.acdfm}. He then asked an AI model for several toy versions
        of this conjecture, obtaining a positive answer for one of them. After
        Campos and Cheng \cite{2026.cc} announced their result, the author asked
        the model to combine both proofs, which it did successfully to yield a
        proof of Theorem \ref{theo:ccs_logn}.

        The original proof was different from the one we give here. We present a
        proof that samples a succession of independent sets from a carefully chosen family,
        and then runs the Campos-Cheng argument. Instead, the original proof
        sampled from all independent sets, choosing them according to certain
        weights. This led to a more involved proof, that could not directly
        apply the argument of Campos and Cheng, but had to do significantly more
        bookkeeping. The idea of restricting to the chosen family is due to the
        author. However, the AI model provided Lemma
        \ref{lemma:global_cover_bound}, which is key for the approach to work.

        All of the writing is the author's, and any mistakes are most probably
        his.
        \section{Overview of the proof}
        \label{sec:overview}

        The two main characters of our argument are the non-existence
        probability $\Pr(\cH[V_q] = \varnothing)$ and the parameter
        $\tau_p(\cH)$. However, a third quantity will play an instrumental role
        as a matchmaker between the two. This is the expected number of pivotal
        elements
        \[
                \E\left[|N_{\cD}(V_p)| \mid V_p \in \cD\right],
        \]
        where $\cD \subseteq \cI(\cH)$ is a non-empty downset of independent
        sets, and we use 
        \[
                N_{\cD}(A) = \left\{v \in V \setminus A \colon (\{v\} \cup A) \not \in \cD\right\}
        \]
        to denote the set of pivotal vertices for a given $A \in \cD$. Let us
        first try to give some motivation as to why this parameter might be
        useful. In the first place, it has already appeared in the work of
        Campos and Samotij \cite{2024.cs} in a slightly different form. Indeed,
        we have the equality
        \begin{equation}
                \label{eq:spatial_property}
                p \E\left[|N_{\cD}(V_p)| \mid V_p \in \cD\right] = \E\left[pn -
                |V_p| \mid V_p \in \cD\right],
        \end{equation}
        which is a straightforward consequence of the spatial
        Markov property of the hard-core model (see, for example, \cite{2027.dk}
        for an introduction to the model in graphs). We give a proof of this
        fact in Section \ref{sec:prelims}. The term on the right is also used in
        \cite[Proposition 2.2]{2024.cs} to lower bound $\Pr(V_p \in
        \cD)$. A second key property is that
        \begin{gather}
                \label{eq:log_russo}
                -\frac{1}{1-p} \E\left[|N_{\cD}(V_p)| \mid V_p \in \cD\right] =
                \frac{\dd}{\dd p} \log
                \Pr(V_p \in \cD).
        \end{gather}
        This is a logarithmic version of the Margulis-Russo formula (see
        \cite{1999.grimmett,2014.odonnell} for the usual version). On account of
        this property, it is natural that this parameter plays an important role
        when trying to understand exponential probability rates, in a similar
        fashion as the usual statement of the Margulis-Russo formula is relevant
        for the study of thresholds.

        Perhaps the clearest motivation is its role in the proof of Campos and
        Cheng \cite{2026.cc}, which we will soon sketch. Before doing so, let us
        state an intermediate lemma where the heart of our argument lies. As in
        \cite{2026.cc}, it is natural to view the proof of Theorem \ref{theo:ccs_logn}  in the
        contrapositive. Namely, we start from a lower bound on $\Pr(\cH[V_q] =
        \varnothing)$ and try to build a cheap cover of $\cH$. Using property
        \eqref{eq:log_russo}, we reduce Theorem \ref{theo:ccs_logn} to the proof
        of the following lemma.
        \begin{lemma}
                \label{lemma:bound_occupancy}
                Let $k \geq 2$, $n \geq 3$ be integers, and $\cH$ a $k$-bounded
                hypergraph on a vertex set $V$ of size $n$. Set $\kappa = 2^{9}
                \log k \log n$ and let $0 < \kappa p < 1$. Then
                \begin{equation}
                        \label{eq:bound_occupancy}
                        \tau_p(\cH) \leq
                        2 p \E\left[|N_{\cD}(V_{\kappa p})| \mid V_{\kappa p} \in
                        \cD\right]
                \end{equation}
                holds for any non-empty downset $\cD \subseteq \cI(\cH)$.
        \end{lemma}
        The proof of Lemma \ref{lemma:bound_occupancy} is essentially the same
        as the proof of Lemma 2.2 in \cite{2026.cc} with one key twist. To see
        this, let us first highlight some points of their proof. Inspired by the
        approach of Park and Pham to the Kahn-Kalai conjecture \cite{2024.pp},
        they take a sequence of random sets $X_1, \dots, X_{\ell}$  of length
        $\ell = O(\log k \log n)$, where every step is sampled at rate $p$, and
        use them to successively reduce the uniformity of the hypergraph one
        wants to cover. We point out three key features of their argument:
        \begin{itemize}
                \item The random set $X_{i+1}$ is sampled from $V_{p} \mid X_1 \cup
                        \dots \cup X_{i} \cup V_p \in \cI(\cH)$. This ensures
                        that $U_i = X_1 \cup \dots \cup X_{i}$ is an independent
                        set, which is crucial for the following point.
                \item Let $\cH_i$ be the hypergraph one wants to cover at step
                        $i$ (initially $\cH_1$ is the hypergraph after a first
                        application of a container theorem to $\cH$). The set $U_i$ is used to
                        define the \emph{fragments} of $\cH_i$. Their precise
                        definition is somewhat involved, but one should think of
                        it as selecting certain non-empty subsets of members in
                        \[
                              \{E \setminus U_i \colon E \in \cH_i\}.
                        \]
                        Here the fact that $U_i \in \cI(\cH_i)$ is key to ensure
                        that fragments are non-empty and may be used in a cover
                        of $\cH_i$. One then splits
                        according to the size of fragments: large ones are added
                        to the cover, while small ones form $\cH_{i+1}$, which
                        is the set of remaining edges to cover, but is
                        guaranteed to have a better bound on its uniformity.
                \item If $\cG_i$ is the set of large fragments at step $i$, its
                        expected weight $\E[w_p(\cG_i)]$ is bounded in terms of
                        $\E\left[|N_{\cI(\cH)}(U_i)|\right]$. This quantity may
                        then be bounded using certain properties of $\cH$
                        deduced from a previous application of a hypergraph
                        container theorem.
        \end{itemize}

        The main difference in our argument is that, instead of conditioning
        $X_i$ at each step on $U_i \in \cI(\cH)$, we condition on 
        $U_i \in \cD^* \subseteq \cI(\cH)$, a  downset minimising the
        right-hand side of \eqref{eq:bound_occupancy}. Crucially, the fact that
        $\cD^*$ is a minimiser allows us to bound
        $\E[|N_{\cD^*}(U_i)|]$ in terms of $\E[|N_{\cD^*}(V_{\kappa p})| \mid
        V_{\kappa p} \in
        \cD^*]$ and hence to bound the
        weight of large fragments. This is enough to carry the whole argument
        through.

        \section{Preliminaries}
        \label{sec:prelims}
        Let us first fix a small amount of notation. Hypergraphs are finite and
        have no empty edges, and a $k$-bounded hypergraph has edges of size at
        most $k$. We write $V_p$ for the random subset of $V$ obtained by
        retaining each vertex independently with probability $p$, and $\cI(\cH)$
        for the family of independent sets of $\cH$.

        For a family of sets $\cD$, we write its link at $X$ as
        \[
                \cD_{X} = \{I \subseteq V\setminus X  \colon I \cup X
                \in \cD\}.
        \]
        In some of our proofs, it will be more comfortable to write
        probabilities in terms of partition functions. Given a downset $\cD$, we
        define its partition function to be
        \[
                Z_{\cD}(\lambda) = \sum_{I \in \cD} \lambda^{|I|}.
        \]
        It provides a useful formula to calculate conditional probabilities:
        \begin{equation}
                \label{eq:partition_func}
                \Pr(V_p = A \mid V_p \in \cD) =
                \frac{p^{|A|}(1-p)^{n-|A|}}{\Pr(V_p \in \cD)} =
                \frac{(p/(1-p))^{|A|}}{Z_{\cD}(p/(1-p))},
        \end{equation}
        where $V$ is a set of size $n$ and $A \in \cD$.
        For example, we may use this to prove some of the properties we
        mentioned of the expected number of pivotal vertices.
        \begin{proof}[Proof of \eqref{eq:spatial_property} and
                \eqref{eq:log_russo}]
                We first prove \eqref{eq:spatial_property}. Set $\lambda =
                p/(1-p)$. Using \eqref{eq:partition_func} we have that
                \[
                        \E[|V_p| \mid V_p \in \cD] = \sum_{I \in \cD}
                \frac{|I|\Pr(V_p = I)}{\Pr(V_p \in \cD)} =
                        \frac{1}{Z_{\cD}(\lambda)}\sum_{I \in \cD}
                        |I|\lambda^{|I|}.
                \]
                Now
                \[
                        \sum_{I \in \cD} |I| \lambda^{|I|-1} =
                \sum_{I \in \cD} \sum_{v \in I} \lambda^{|I|-1}
                = \sum_{J \in \cD}\lambda^{|J|}(n - |N_{\cD}(J)|-|J|),
                \]
                where in the last equality we applied the change of variables
                $J=I \setminus \{v\}$ and  used that $\cD$ is a downset.
                Multiplying by $\lambda/Z_{\cD}(\lambda)$ we obtain
                \[
                        \E[|V_p| \mid V_p \in \cD] = \lambda \E[n -
                        |N_{\cD}(V_p)| - |V_p| \mid V_p \in \cD],
                \]
                which, after reordering, gives the desired equality.

                Similar reasoning also yields \eqref{eq:log_russo}, but let us
                show how it may be deduced from the usual Margulis-Russo
                formula. Indeed, we know that
                \[
                        \frac{\dd}{\dd p}\Pr(V_p \in \cD) = -\sum_{v \in V}
                        \Pr(V_p \setminus \{v\} \in \cD, V_p \cup \{v\} \not \in
                \cD).
                \]
                A fixed event in the sum is independent of the event $v \in
                V_p$, since it only depends on the other coordinates. Therefore,
                for a
                fixed $v \in V$ we have
                \begin{align*}
                        \Pr(V_p \setminus \{v\} \in \cD, V_p \cup \{v\} \not \in
                        \cD)\Pr(v \not \in V_p) &=
                        \Pr(v \not \in V_p, V_p \in \cD, V_p
                        \cup \{v\} \not \in \cD) \\ &= \Pr(v \in N_{\cD}(V_p) \mid V_p \in
                        \cD)\Pr(V_p \in \cD).
                \end{align*}
                Summing over all $v$ and using the Margulis-Russo formula gives
                \eqref{eq:log_russo}.
        \end{proof}

        We will often use without mentioning it that $\tau_p(\cH)/p$ is
        increasing. Indeed, this follows from the fact that $w_p(\cG)/p \leq
        w_q(\cG)/q$ for any $0 < p < q$ and any cover $\cG$ of $\cH$ that does
        not contain the empty set.
        
        We now use these properties to reduce Theorem \ref{theo:ccs_logn} to our
        main lemma.
        \begin{proof}[Proof of Theorem \ref{theo:ccs_logn} assuming Lemma
                \ref{lemma:bound_occupancy}]
                Note that here $\kappa = 2^{10} \log k \log n$, so Lemma
                \ref{lemma:bound_occupancy} holds with $\kappa/2$.
                Using \eqref{eq:log_russo} in the equality and then Lemma
                \ref{lemma:bound_occupancy} with $\cD = \cI(\cH)$, we obtain
                \begin{align*}
                        -\log(\Pr(V_{\kappa p} \in \cI(\cH))) \geq&
                        \log(\Pr(V_{\kappa p/2} \in \cI(\cH))) -
                        \log(\Pr(V_{\kappa p} \in
                        \cI(\cH))) \\
                        =& \int_{\kappa p/2}^{\kappa p} \frac{1}{1-s}
                        \E[|N_{\cD}(V_{s})| \mid V_s \in \cI(\cH)] \dd s \\
                        \geq& \int_{\kappa p/2}^{\kappa p}
                        \frac{\tau_{2s/\kappa}(\cH)}{4s/\kappa} \dd s\\
                        \geq& \frac{\kappa p}{2} \frac{\tau_{p}(\cH)}{2p} =
                        \frac{\kappa \tau_p(\cH)}{4}.
                \end{align*}
        Exponentiating gives the desired inequality.
        \end{proof}

        \section{Main argument}
        \label{sec:main_proof}
        The goal of this section is to prove Lemma \ref{lemma:bound_occupancy}.
        As we mentioned before, the proof strategy closely follows that of Lemma
        2.2 in \cite{2026.cc}. We fix the following throughout the section.
        First, a $k$-bounded hypergraph $\cH$ on a vertex set $V$ of size
        $|V|=n$, and parameters $\kappa = 2^{9} \log k \log n$ and $0 < p <
        1/\kappa$. These are all given by the statement of the lemma. We also
        set $q = \kappa p$ to keep formulas shorter and define
        \[
                \cD^* \in \operatorname*{arg\,min}_{\cD \subseteq \cI(\cH)}
                \E[|N_{\cD}(V_q)| \mid V_q \in \cD],
        \]
        where the minimum is taken among all non-empty downsets $\cD \subseteq
        \cI(\cH)$, and one may take an arbitrary minimiser if it is not
        unique.

        We will iteratively build a random hypergraph $\cG$, a cover of $\cH$
        satisfying $\E[w_p(\cG)] \leq 2p\E[|N_{\cD^*}(V_q)| \mid V_q \in \cD^*]$. This
        will prove Lemma \ref{lemma:bound_occupancy} by averaging.
        The cover $\cG$  is obtained by sampling successive random sets from $\cD^*$
        and decreasing the uniformity of the hypergraph that one aims to cover
        at each step. In fact, we will bound uniformities by a sequence $k_1,
        k_2, \dots, k_i, \dots$ where $k_1 = k$ and
        \[
                k_{i+1} = \left\lfloor\left(1-\frac{1}{4 \log n}\right)
                k_i\right\rfloor.
        \]
        Let $\ell$ be the first index with $k_{\ell} = 1$, so $k_{\ell+1} = 0$.
        Note that $\ell$ satisfies $\ell \leq 4 (\log k) (\log n) \leq
        \kappa/128$. We may now
        properly define the random cover $\cG$, for which we introduce three
        random sequences:
        \begin{itemize}
                \item A sequence of sets $X_1, \dots, X_\ell$. We think of these as
                        successive random bites of the vertex set $V$.
                        Crucially, we will choose them in such a way that $X_1
                        \cup \dots \cup X_\ell \in \cD^* \subseteq \cI(\cH)$. We also
                        write $U_i = X_1 \cup \dots \cup X_i$ for the union of the
                        first $i$ sets in the sequence.
                \item A sequence of hypergraphs $\cH_1, \dots, \cH_\ell$, such
                        that $\cH_i$ is $k_i$-bounded. These are the edges that
                        we still wish to cover at a given step.
                \item A sequence of hypergraphs $\cG_1, \dots, \cG_\ell$. These are
                        the edges that we add to the cover at every
                        step, so that the final cover will be $\cG = \cG_1 \cup
                        \dots \cup \cG_\ell$.
        \end{itemize}

        More concretely, for the sequence of sets we define $X_1 \sim V_r \mid
        V_r \in \cD^*$, and, for $i < \ell$, sample
        \begin{equation}
                \label{eq:sampling_xi}
                X_{i+1} \sim (V\setminus U_i)_{r} \mid U_{i+1} \in \cD^*,
        \end{equation}
        where $0< r < 1$ satisfies $(1-r)^{4 \ell} = 1-q$. The intuition for the
        value of $r$ is that if $Y_1, \dots, Y_{4\ell} \sim V_r$ are independent,
        then $Y_1 \cup \dots \cup Y_{4\ell}$ has the law of $V_{q}$, so it is
        the appropriate rate to obtain a density of $q$ in $4\ell$ steps. From
        the union bound it follows that $4\ell r \geq q$, from which we deduce
        that $r \geq 32p$, a simple estimate that we will use later on.

        For the sequences of hypergraphs, initially set $\cH_1 = \cH$. At
        every step, we consider the family of \emph{fragments}
        $\Frags_{U_i}(\cH_i)$ (which we will define in a moment). We then split
        the fragments according to their size, so that 
        \[
                \cH_{i+1} = (\Frags_{U_i}(\cH_i))_{\leq k_{i+1}} \qquad \cG_{i} =
                (\Frags_{U_i}(\cH_i))_{> k_{i+1}}.
        \]

        To define our family of fragments, it is convenient to introduce some
        notation.
        In the following definition, one should think of $E$ as an edge and
        $\cD$ as a decreasing family of independent sets.
        \begin{definition}
                Let $\cD$ be a downset on the vertex set $V$. For two sets $E, U
                \subseteq V$ with $U \cup E \not \in \cD$, define the
                \emph{residue} of $E$ in $\cD$ with respect to $U$ to be
                $\Res_U(E, \cD) = X \setminus U$, where $X$ has minimum size
                among sets satisfying $U \subseteq X \subseteq U \cup E$ and $X
                \not \in \cD$, with ties broken by a fixed ordering.
        \end{definition}
        With this notation, $\Res_{U_i}(E, \cI(\cH_i))$ corresponds to Park and
        Pham's \cite{2024.pp} notion of minimal fragment. However, if we stop
        here, we lose the ability to control the number of pivotal vertices of
        $\cH_i$. The key idea in \cite{2026.cc} is to apply this operation twice
        with respect to different families of independent sets. In our case, we
        define
                \[
                        \Frag_{U_i}(E, \cH_i) = \Res_{U_i}(\Res_{U_i}(E,
                        \cI(\cH_i)), \cD^*),
                \]
                and $\Frags_{U_i}(\cH_i)$ to be the family of all
                $\Frag_{U_i}(E, \cH_i)$ for $E \in \cH_i$, without repetitions.
                As we will later see in detail, taking the residue in $\cD^*$ allows us to control the expected number of pivotal
                vertices. However, $\cD^*$ may be the family of independent sets
                of a hypergraph of unbounded uniformity, which would also cause
                our bounds to break down. This is compensated by
                first taking the residue in $\cI(\cH_i)$. In \cite{2026.cc},
                the definition of fragments is similar, but they use $\cI(\cH)$
                in the second reduction instead of $\cD^*$. Before beginning our
                proof in earnest, we prove some relevant properties of the
                hypergraph formed by fragments. The first one guarantees that
                it is well defined.
                \begin{observation}
                        \label{obs:welldefined}
                        For every $1 \leq i \leq \ell$ and edge $E \in \cH_i$,
                        both residues are well defined and
                        $U_i \cup \Frag_{U_i}(E, \cH_i) \not \in \cD^*$.
                \end{observation}
                \begin{proof}
                        We prove by induction that $U_{i-1} \cup E \not \in
                        \cD^*$, with the understanding that $U_0 = \varnothing$.
                        The case $i=1$ holds because $\cH_1 = \cH$ and $\cD^*
                        \subseteq \cI(\cH)$, so $E \not \in \cD^*$ for any $E
                        \in \cH$.

                        Assume that $U_{i-1} \cup E' \not \in \cD^*$ for every $E'
                        \in \cH_i$. In particular, $U_i \in \cI(\cH_i)$ since
                        $U_i \in \cD^*$ and $\cD^*$ is a downset. For $E \in \cH_i$, the first residue $R
                        = \Res_{U_i}(E, \cI(\cH_i))$ is well defined because
                        $U_i \cup E$ contains $E$. By definition $U_i \cup R$
                        contains some $E' \in \cH_i$. Hence $U_i \cup R \not \in
                        \cD^*$, so the fragment $F = \Res_{U_i}(R, \cD^*)$ is
                        well defined and by construction $U_i \cup F \not \in
                        \cD^*$. This proves our claim for $i$ and also provides
                        the inductive step, since edges in $\cH_{i+1}$ are
                        in particular fragments.
                \end{proof}

        Once we know the hypergraph $\cG$ is well defined, we should also check
        it actually gives a cover.
        \begin{observation}
                At every step $1 \leq i \leq \ell$, the family
                $\Frags_{U_i}(\cH_i)$ forms a cover of $\cH_i$, and $\cG_1 \cup
                \dots \cup \cG_{i-1} \cup \cH_i$ forms a cover of $\cH$. In
                particular, $\cG = \cG_1
                \cup \dots \cup \cG_{\ell}$ is a cover of $\cH$.
        \end{observation}
        \begin{proof}
                We first show that $\Frags_{U_i}(\cH_i)$ is a cover of $\cH_i$.
                In fact, we see that $\varnothing \neq \Frag_{U_i}(E, \cH_i) \subseteq
                E$ for all $E \in \cH_i$, which implies that the family of
                fragments forms a cover.

                With that in mind, let $R = \Res_{U_i}(E, \cI(\cH_i))$. The fact
                that $R \subseteq E$ is clear from its definition. On the other
                hand, if $R =
                \varnothing$, then $U_i \not \in \cI(\cH_i)$. In that case,
                there exists $E' \in \cH_i$ with $E' \subseteq U_i$. Then, by
                Observation \ref{obs:welldefined}, we know that $U_i = U_i \cup
                E' \not \in \cD^*$, a contradiction with the definition of
                $U_i$. Therefore $\varnothing \neq R \subseteq E$, and similar
                reasoning shows that $\varnothing \neq \Res_{U_i}(R, \cD^*) \subseteq
                R \subseteq E$. Thus $\cG_i \cup \cH_{i+1} =
                \Frags_{U_i}(\cH_i)$ covers $\cH_i$, and iterating from $\cH_1 =
                \cH$ proves the desired statement.
        \end{proof}

        We also need the following simple but important fact about the first
        residue.
        \begin{observation}
                \label{obs:minimality}
                Let $E, E' \in \cH_i$ be edges satisfying $E' \subseteq U_i \cup
                \Res_{U_i}(E, \cI(\cH_i))$. Then $\Res_{U_i}(E, \cI(\cH_i))
                \subseteq E'$.
        \end{observation}
        \begin{proof}
                Write $R = \Res_{U_i}(E, \cI(\cH_i))$. Note that $U_i \subseteq
                U_i \cup E' \subseteq U_i \cup R \subseteq U_i \cup E$.
                By the definition of $R$, we have that $|U_i \cup E'| \geq |U_i
                \cup R|$ and so $U_i \cup E' = U_i \cup R$. Since $R \cap U_i =
                \varnothing$, we get $R \subseteq E'$.
        \end{proof}

        Finally, we need to bound the expected weight of $\cG$. We break this
        estimate into two lemmas, one where we relate the weight of $\cG_i$ to
        the number of pivotal vertices for $U_i$, and a second one where we
        bound this quantity in terms of $\E[|N_{\cD^*}(V_{q})| \mid V_q \in
        \cD^*]$, which is our main goal.

        We first address the bound on the weight of $\cG_i$.
        The proof uses what Campos and Cheng call a \emph{switching}
        argument, a technique introduced in extremal combinatorics by Alweiss, Lovett, Wu
        and Zhang \cite{2021.alwz}, inspired by Razborov's proof of Håstad's switching
        lemma \cite{1995.razborov}. The essential idea is, when estimating the size of a
        certain family, to encode it using different parameters from the ones
        provided by its definition, which hopefully yield a change of measure
        that simplifies the estimate. This hazy definition is best understood
        through examples, see \cite{2026.cc} for further discussion.
        \begin{lemma}
                \label{lemma:local_cover_bound}
                For every step $1 \leq i \leq \ell$,  we may bound the expected weight of
                the edges added to the cover by
                \[
                        \E[w_p(\cG_i)] \leq
                        \frac{p\E[|N_{\cD^*}(U_i)|]}{3^{k_i-1}}.
                \]
        \end{lemma}
        \begin{proof}
                Throughout the proof, we condition on the values of $X_1,
                \dots, X_{i-1}$, so that $U_{i-1}$ and $\cH_i$ are fixed.
                Write $\mu(A) = \Pr(U_i = A \mid X_1, \dots, X_{i-1})$
                for all $A \subseteq V$.

                Then, since $\cG_i =
                (\Frags_{U_i}(\cH_i))_{> k_{i+1}}$, we have
                \[
                        \E[w_p(\cG_i) \mid X_1, \dots, X_{i-1}] =
                        \sum_{U_{i-1} \subseteq A
                                \in \cD^*}\sum_{\substack{F \in
                        \Frags_{A}(\cH_i)\\|F| > k_{i+1}}}
                        p^{|F|} \mu(A).
                \]
                For each pair $(A, F)$ in the sum, fix an edge $E \in \cH_i$
                with $F = \Frag_A(E, \cH_i)$, and
                let $R=\Res_A(E, \cI(\cH_i))$. 
                Observation \ref{obs:minimality}
                says that $F \subseteq R \subseteq \phi(A \cup R)$, where $\phi
                \colon \cP(V) \setminus \cI(\cH_i) \to \cH_i$ maps a set that is
                not independent to a fixed edge contained in it.
                By the definition of a fragment,
                we know that $A \cup F \not \in \cD^*$, but any of its proper subsets
                containing $A$ belongs to $\cD^*$. Choose the first $v \in F$ in
                a fixed ordering and write 
                \[
                        B = A \cup (F \setminus \{v\})\qquad T = R \setminus F.
                \]
                Then $B \in
                \cD^*$ by the previous reasoning and $v \in N_{\cD^*}(B)$.
                Since $A\cap F=\varnothing$, we have $A=B\setminus F$ and
                $|B|=|A|+|F|-1$.
                Applying  \eqref{eq:partition_func} with $\lambda =
                r/(1-r)$, we have that
                \[
                        \mu(A) = \Pr(U_i = B\setminus F \mid X_1, \dots,
                        X_{i-1}) =
                        \frac{\lambda^{|B \setminus
                        U_{i-1}|-|F|+1}}{Z_{\cD^*_{U_{i-1}}}(\lambda)} = \lambda^{-|F|+1}
                        \mu(B) \leq r^{-|F|+1} \mu(B).
                \]
                So, for $|F| > k_{i+1}$, we have $p^{|F|} \mu(A) \leq
                p \mu(B) / 8^{k_{i}-1}$. Let $M(B)$ stand for the total number of
                tuples $(B, v, T, F)$ that may be produced by pairs $(A, F)$ in
                the first sum. Then, since $(B, v, T, F)$ determines $(A, F)$,
                we have
                \[
                        \E[w_p(\cG_i) \mid X_1, \dots, X_{i-1}] \leq \sum_{B \in \cD^*} \frac{M(B) p
                        \mu(B)}{8^{k_i-1}}.
                \]

                We now upper bound $M(B)$.
                For a fixed value of $B \in \cD^*$, there are at most
                $|N_{\cD^*}(B)|$ choices for a value of $v$. Once $B$ and $v$
                are fixed, there are at most $n^{k_i - k_{i+1}-1}$ choices for $T$
                because $|T| < k_i - k_{i+1}$. Once $T$ is also fixed, there are
                at most $2^{k_i-1}$ choices for $F$ because $F \subseteq \phi(A
                \cup R) = \phi(B \cup \{v\} \cup T)$ and $v \in F$. Putting this
                together implies that
                \begin{align*}
                        \E[w_p(\cG_i) \mid X_1, \dots, X_{i-1}] &\leq \frac{p
                        n^{k_i-k_{i+1}-1}}{4^{k_i-1}}
                        \sum_{B \in \cD^*}|N_{\cD^*}(B)| \mu(B) \\
                        &\leq \frac{
                        p\E[|N_{\cD^*}(U_i)| \mid X_1, \dots, X_{i-1}]}{3^{k_i-1}},
                \end{align*}
                where we used that $k_{i} - k_{i+1} \leq \frac{k_i}{4 \log n} +
                1$. Averaging over $X_1, \dots, X_{i-1}$ gives the claimed
                bound.
        \end{proof}
        The expected number of pivotal vertices at $U_i$ may be bounded by the
        expected pivotal count one would obtain by taking a single set instead
        of $\ell$ of them.
        \begin{lemma}
                \label{lemma:global_cover_bound}
                For every $1 \leq i \leq \ell$, we have the bound
                \[
                        \E[|N_{\cD^*}(U_i)|] \leq
                        \frac{4}{3}\E[|N_{\cD^*}(V_{q})| \mid V_{q} \in \cD^*].
                \]
        \end{lemma}
        \begin{proof}
                To compare $U_i$ with $V_q$ it is useful to extend the
                definition of $X_j$ and $U_j$ up to $j=4\ell$ by sampling as in
                \eqref{eq:sampling_xi}. The cover still uses only the first
                $\ell$ steps.
                To keep formulas shorter, define $U \sim
                V_{q} \mid V_{q} \in \cD^*$, the random variable we want to
                compare with $U_i$. By \eqref{eq:spatial_property}, we know that
                $\cD^*$ maximises
                $\E[|V_q| \mid V_q \in \cD]$ among all non-empty downsets $\cD
                \subseteq \cI(\cH)$. We first deduce from this that $|U|$
                correlates positively with increasing functions. Indeed, any
                non-empty downset $\cD \subseteq \cD^*$ satisfies
                \[
                        \E[|U|\bI_{\cD}(U)] =
                        \E[|V_{q}| \mid V_{q} \in \cD]\frac{\Pr(V_{q} \in
                        \cD)}{\Pr(V_{q} \in \cD^*)} \leq
                        \E[|U|]\E[\bI_{\cD}(U)].
        \]
                Any non-negative decreasing function on $\cD^*$ may be written
                as a linear combination of characteristic functions of downsets
                with positive terms (one may do this using a layer-cake
                representation). Adding the previous inequality gives
                \begin{equation}
                        \E[|U|f(U)] \leq \E[|U|]\E[f(U)]
                \end{equation}
                for any nonnegative decreasing function $f \colon \cD^* \to
                \bR_{\geq 0}$. The same holds for all decreasing functions on
                $\cD^*$, as one may see by adding a constant to ensure positivity,
                and applying the previous inequality. By taking the negation of
                $f$, we see that
                \begin{equation}
                        \label{eq:negative_correlation}
                        \E[|U|f(U)] \geq \E[|U|]\E[f(U)]
                \end{equation}
                for any increasing function $f \colon \cD^* \to \bR$.
                
                Now set
                \begin{align*}
                        \phi \colon \cD^* &\to \bR\\
                        A & \mapsto \frac{\Pr(U_{4\ell} = A)}{\Pr(U = A)}.
                \end{align*}
                Assume for now that $\phi$ is increasing. Then,
                applying \eqref{eq:negative_correlation} in the first inequality
                and \eqref{eq:spatial_property} in the last equality we have
                \[
                        \E[|U_{4\ell}|] =
                        \E_U[|U|\phi(U)] \geq
                        \E_U[|U|]\E_U[\phi(U)] =
                        \E[|U|] = q(n - \E[|N_{\cD^*}(U)|]),
                \]
                since $\E_U[\phi(U)] = \sum_{A \subseteq V} \Pr(U_{4\ell} = A) =
                1$. If we condition on the first $j - 1$ steps, we have that
                $N_{\cD^*_{U_{j-1}}}(X_j) = N_{\cD^*}(U_{j})$. Applying
                \eqref{eq:spatial_property} and averaging gives
                \[
                        \E[|U_{j}| - |U_{j-1}|] = \E[|X_j|] =
                        r\big(n-\E[|U_{j-1}|] - \E[|N_{\cD^*}(U_{j})|]\big).
                \]
                Reordering gives $\E[|U_j|] = rn - r\E[|N_{\cD^*}(U_j)|] +
                (1-r)\E[|U_{j-1}|]$, and after iterating this we obtain
                \[
                        \E[|U_{4\ell}|] = qn - \sum_{j=1}^{4\ell}r (1-r)^{4\ell-j}
                                \E[|N_{\cD^*}(U_j)|].
                \]
                Comparing this with the previous lower bound implies that
                \[
                        \sum_{j=1}^{4\ell}r (1-r)^{4\ell-j}
                        \E[|N_{\cD^*}(U_j)|] \leq q\E[|N_{\cD^*}(U)|].
                \]
                Notice that $U_i \subseteq U_j$ for $j \geq i$ and then
                $N_{\cD^*}(U_i) \subseteq N_{\cD^*}(U_j)$ because $U_j \in
                \cD^*$, so pivotal elements for $U_i$ cannot be included in
                $U_j$. Therefore, since $i \leq \ell$, the previous bound gives
                \begin{multline*}
                        q \E[|N_{\cD^*}(U)|] \geq
                        \sum_{i \leq j \leq 4\ell}r(1-r)^{4\ell-j}
                        \E[|N_{\cD^*}(U_i)|] \geq
                        (1-(1-r)^{3\ell})  \E[|N_{\cD^*}(U_i)|]\\ =
                        (1-(1-q)^{3/4}) \E[|N_{\cD^*}(U_i)|] \geq \frac{3}{4} q\E[|N_{\cD^*}(U_i)|].
                \end{multline*}

                Thus, we are done if we show that $\phi$ is increasing. For
                that purpose let $A \subseteq V$ be a set of vertices and $v \in V
                \setminus A$ a vertex such that $A, A \cup\{v\} \in \cD^*$.
                Using \eqref{eq:partition_func}, we first observe that
                \begin{align*}
                        \Pr(U_{4\ell} = A)
                        &= \sum_{A_1 \sqcup \dots 
                        \sqcup A_{4\ell}= A}\Pr(X_1 = A_1) \cdots \Pr(X_{4\ell} =
                        A_{4\ell} \mid X_1 = A_1, \dots, X_{4\ell-1} = A_{4\ell-1})\\
                        &= \sum_{A_1 \sqcup \dots 
                        \sqcup A_{4\ell}= A}
                                \frac{\lambda^{|A|}}{Z_{\cD^*}(\lambda)
                                        Z_{\cD^*_{B_1}}(\lambda)
                                \cdots Z_{\cD^*_{B_{4\ell-1}}}(\lambda)},
                \end{align*}
                where $B_j = A_1 \cup \dots \cup A_j$ and $\lambda = r/(1-r)$.
                Now, notice that
                \[
                        (1+\lambda)Z_{\cD^*_{X \cup \{v\}}}(\lambda) \leq Z_{\cD^*_X}(\lambda)
                \]
                for $X \subseteq A$, since every member
                        of $\cD^*_{X \cup \{v\}}$ lies in $\cD^*_{X}$, and its union
                        with $\{v\}$ also does. As before, in the following sum
                        we let $B_j' = A_1' \cup \dots \cup A_j'$.
                        Choosing to which $A_j'$ the vertex $v$ belongs gives
                \begin{align*}
                        \Pr(U_{4\ell} = A \cup \{v\}) =&
                        \sum_{A_1' \sqcup \dots \sqcup A_{4\ell}'= A \cup \{v\}}
                        \frac{\lambda^{|A|+1}}{Z_{\cD^*}(\lambda) Z_{\cD^*_{B_1'}}(\lambda)
                        \cdots Z_{\cD^*_{B_{4\ell-1}'}}(\lambda)}\\
                        \geq& \sum_{j = 1}^{4\ell} \lambda (1+\lambda)^{4\ell-j}
                        \sum_{A_1 \sqcup \dots \sqcup A_{4\ell}= A}
                        \frac{\lambda^{|A|}}{Z_{\cD^*}(\lambda)
                                Z_{\cD^*_{B_1}}(\lambda) \cdots
                        Z_{\cD^*_{B_{4\ell-1}}}(\lambda)} \\
                        =& ((1+\lambda)^{4\ell}-1) \Pr(U_{4\ell} = A) \\
                        =&  \frac{q}{1-q}
                        \Pr(U_{4\ell} = A).
                \end{align*}
                This implies that
                \[
                        \frac{\Pr(U_{4\ell} = A \cup \{v\})}{\Pr(U_{4\ell} = A)}
                        \geq \frac{q}{1-q} = \frac{\Pr(U = A \cup
                        \{v\})}{\Pr(U = A)}.
                \]
                Reordering this inequality gives that $\phi$ is increasing, and
                finishes our proof by the previous reasoning. \qedhere
        \end{proof}

        Our desired proof is now straightforward.
        \begin{proof}[Proof of Lemma \ref{lemma:bound_occupancy}]
                Let $\cG$ be the random cover of $\cH$ defined in this section.
                Using first Lemma \ref{lemma:local_cover_bound} and then Lemma
                \ref{lemma:global_cover_bound}, we obtain
                \begin{align*}
                        \E[w_p(\cG)] \leq \sum_{i=1}^\ell \frac{p}{3^{k_i-1}}
                        \E[|N_{\cD^*}(U_i)|] \leq 
                2 p \E[|N_{\cD^*}(V_q)| \mid V_q \in \cD^*].
                \end{align*}
                By averaging, there exists a cover $\cG$ witnessing
                \eqref{eq:bound_occupancy}.
        \end{proof}
        \section{The lower tail}
        \label{sec:lower_tail}
        We now turn to the proof of Theorem \ref{theo:lower_tail_ccs}. As we
        mentioned in the introduction, we use the non-existence result (Theorem
        \ref{theo:ccs_logn}) to obtain the lower tail statement. Our proof
        splits cleanly in two steps:
        \begin{itemize}
                \item In Lemma \ref{lemma:cover_deviation}, we show that the
                        probability that $\tau_q(\cH[V_{2\alpha}])$ is
                        significantly smaller than the average
                        $\E[\tau_q(\cH[V_{\alpha}])]$ is exponentially small.
                        This is roughly a large deviation inequality for
                        $\tau_q(\cH[V_{\alpha}])$, with the caveat that the two
                        sampling rates differ. In fact, the
                        lemma follows directly from an inequality of Talagrand
                        \cite[Theorem 2.3.4]{1995.talagrand}. We
                        give a short proof for the sake of
                        self-containment.
                        Similar arguments have also appeared in
                        percolation theory (see, for example, results on
                        \emph{exponential steepness} in \cite{2006.grimmett}).
                \item One then only needs to show that
                        $\E[\tau_q(\cH[V_{\alpha}])]$ is larger than
                        $\tau_p(\cH)$. To do this, we note that we may sample
                        $V_{\kappa p}$ in two steps $(V_{\alpha})_q$. Thus,
                        roughly, we may compare the upper bound for
                        $\Pr(\cH[V_{\alpha q}] = \varnothing)$ obtained using
                        Theorem \ref{theo:ccs_logn} in a single step, with the
                        lower bound given by sampling in two steps and applying
                        \eqref{eq:harris_bound} to $\cH[V_{\alpha}]$.
        \end{itemize}

\begin{lemma}
        \label{lemma:reverse_jensen}
        Let $f \colon \cP(V) \to \bR_{\geq 0}$ be an increasing $1$-Lipschitz function
        and let $0 < \alpha \leq 1$. Then
        \[
                \E\left[e^{-f(V_\alpha)}\right] \leq
                e^{-\E[f(V_{\alpha/2})]}.
        \]
\end{lemma}
        \begin{proof}
        We argue by induction. Let us first prove the case where $|V| = 1$,
        which will be useful both for the base case and the inductive step. Let
        $0 \leq x_0 \leq x_1$ satisfy $x_1 - x_0 \leq 1$. We want to show that
                \begin{equation}
                        \label{eq:two_point}
                        \alpha e^{-x_1} + (1-\alpha)e^{-x_0} \leq e^{-\alpha
                        x_1/2 - (1-\alpha/2)x_0}.
                \end{equation}
                Multiplying by $e^{x_0}$ on both sides and substituting
                $t=x_1-x_0$ reduces the inequality to proving
                \[
                        \alpha e^{-t} + (1-\alpha) \leq e^{-\alpha t/2}
                \]
                for $0 \leq t \leq 1$. Since the inequality holds both at
                $t=0$ and $t=1$, and $g(t) = \alpha e^{-t} + (1-\alpha) -
                e^{-\alpha t/2}$ is convex in $t\in [0, 1]$, it also holds for
                all $t \in [0, 1]$.

                Now suppose $V
                = \{v\} \sqcup V'$. Let $f_0(S) = f(S)$, and $f_1(S) = f(S \cup
                \{v\})$, which are both increasing and $1$-Lipschitz. Writing
                $\mu_i = \E[f_i(V'_{\alpha/2})]$, we have $0 \leq \mu_1 - \mu_0
                \leq 1$. Applying first the inductive hypothesis and then
                \eqref{eq:two_point}, we have
                \begin{equation*}
                \begin{multlined}
                        \E[e^{-f(V_\alpha)}] = \alpha \E[e^{-f_1(V'_\alpha)}]
                        +(1-\alpha)\E[e^{-f_0(V'_\alpha)}] \leq \\
                        \leq
                        \alpha e^{-\mu_1} + (1-\alpha)e^{-\mu_0} \leq
                        e^{-\alpha \mu_1/2 - (1-\alpha/2)\mu_0} =
                        e^{-\E[f(V_{\alpha/2})]}. 
                \end{multlined}
                        \qedhere
        \end{equation*}
        \end{proof}
        \begin{lemma}
                \label{lemma:cover_deviation}
                Let $\cH$ be a $k$-bounded hypergraph on a vertex set $V$, and
                let $0 < \alpha \leq 1/2$ and $0 < q \leq 1$.
                Suppose that $\mu = \E\Big[\tau_q(\cH[V_{\alpha}])\Big]$. Then
                \[
                        \Pr(\tau_q(\cH[V_{2\alpha}]) \leq \mu/2) \leq
                        \exp\left(-\frac{\mu}{2q}\right).
                \]
        \end{lemma}
        \begin{proof}
                Apply Lemma \ref{lemma:reverse_jensen} with $f(X) =
                \tau_q(\cH[X])/q$, which is increasing, since a cover of
                $\cH[X]$ is also a cover of $\cH[X']$ for $X' \subseteq X$, and
                also $1$-Lipschitz, since one may add a new vertex as a
                singleton to the minimum cover. This gives
                \[
                        \E\left[\exp\left(-\frac{\tau_q\left(\cH[V_{2\alpha}]\right)}{q}\right)\right] \leq
                \exp\left(-\frac{\mu}{q}\right).
                \]
                Markov's inequality implies that
                \begin{align*}
                        \Pr(\tau_q(\cH[V_{2\alpha}]) \leq \mu/2) &=
                        \Pr\left(\exp\left(-\frac{\tau_q(\cH[V_{2\alpha}])}{q}\right)
                        \geq \exp\left(-\frac{\mu}{2q}\right)\right)\\&
                        \leq
                        \E\left[\exp\left(-\frac{\tau_q(\cH[V_{2\alpha}])}{q}\right)\right]
                \exp\left(\frac{\mu}{2q}\right)\\&
                        \leq \exp\left(-\frac{\mu}{2q}\right).\qedhere
        \end{align*}
        \end{proof}
        \begin{proof}[Proof of Theorem \ref{theo:lower_tail_ccs}]
                Set $\alpha = \kappa p/(2q) \leq 1/2$ and $\mu
                =\E_{\alpha}[\tau_q(\cH[V_{\alpha}])]$. Applying Lemma
                \ref{lemma:cover_deviation} gives
                \[
                        \Pr(\tau_q(\cH[V_{2 \alpha}]) \leq \mu/2) \leq
                        \exp\left(-\frac{\mu}{2q}\right),
                \]
                so our result follows if $\mu \geq 2\tau_p(\cH)$.

                To see this, set
                $q' = q/2$ and sample $(V_{\alpha})_{q'}$. Using
                \eqref{eq:harris_bound} on $\cH[V_\alpha]$ and then Jensen's
                inequality gives
                \[
                        \Pr(\cH[V_{\alpha q'}] = \varnothing) =
                        \E_{\alpha}[\Pr(\cH[(V_{\alpha})_{q'}] = \varnothing
                        \mid V_{\alpha})] \geq
                \E_{\alpha}[\exp(-\tau_{q}(\cH[V_{\alpha}]))] \geq
                        \exp(-\mu).
                \]
                Since $\alpha q' = \kappa p/4$, Theorem
                \ref{theo:ccs_logn} applied at $2p$ gives that
                $\Pr(\cH[V_{\alpha q'}] = \varnothing) \leq
                \exp(-\tau_{2p}(\cH))$. Comparing with the
                previous bound we obtain
                \[
                        \mu \geq
                        \tau_{2p}(\cH) \geq 2\tau_{p}(\cH).\qedhere
                \]
        \end{proof}
        
        This allows us to deduce a corresponding container statement.
        \begin{proof}[Proof of Theorem \ref{theo:containers}]
                Define the auxiliary hypergraph
                \[
                        \cA = \{X \subseteq V \colon \tau_q(\cH[X]) > \delta pn\},
                \]
                which has unbounded uniformity and is defined so that $\cI(\cA)$
                is precisely the family of sets that admit a cheap cover. 
                Set $\alpha = \kappa p /(2q) \leq \delta/2$, and apply
                Theorem B in \cite{2024.cs} to $\cA$ with
                $p' = \alpha$ and $\delta'=\delta$. We obtain $\cS \subseteq
                \cP(V)$,
                $f \colon \cP(V) \to \cS$ and $g \colon \cS \to \cP(V)$ such
                that:
                \begin{itemize}
                        \item Each $S \in \cS$ has at most $\alpha n/\delta$ elements.
                        \item For each $I \in \cI(\cA)$, we have $f(I) \subseteq
                                I \subseteq g(f(I))$.
                        \item For every $S \in \cS$, letting $C = g(S)$,
                                \[
                                        \Pr(C_{\alpha} \in \cI(\cA)) \geq
                                        (1-\alpha)^{\delta n}.
                                \]
                \end{itemize}
                By definition $C_{\alpha} \in \cI(\cA)$ if
                $\tau_q(\cH[C_\alpha]) \leq \delta pn$. On account of Theorem
                \ref{theo:lower_tail_ccs}, we know that
                \[
                        \mathbb{P}\left(C_{\alpha} \in \cI(\cA)\right)
                        \leq \exp\left(-\frac{\tau_p(\cH[C])}{q}\right).
                \]
                Comparing both bounds we obtain that
                \[
                        \tau_p(\cH[C]) \leq 2\alpha \delta q n = \kappa \delta pn.
                \]
        \end{proof}
        
        \printbibliography
\end{document}